\documentclass[11pt]{article}

\usepackage[margin=1.15in]{geometry}
\usepackage{amsmath,amssymb,amsthm,mathtools}
\usepackage[T1]{fontenc}
\usepackage{lmodern}
\usepackage{microtype}
\usepackage{tikz}
\usepackage{subcaption}
\usetikzlibrary{decorations.pathreplacing}
\usepackage[colorlinks=true,linkcolor=blue,citecolor=blue]{hyperref}

\usepackage{authblk}

\definecolor{fomcol}{HTML}{0072B2}
\definecolor{romcol}{HTML}{D55E00}
\definecolor{ovlcol}{HTML}{009E73}
\definecolor{hybcol}{HTML}{333333}

\theoremstyle{plain}
\newtheorem{theorem}{Theorem}[section]
\newtheorem{lemma}[theorem]{Lemma}
\newtheorem{proposition}[theorem]{Proposition}
\newtheorem{corollary}[theorem]{Corollary}

\theoremstyle{definition}
\newtheorem{assumption}[theorem]{Assumption}

\theoremstyle{remark}
\newtheorem{remark}[theorem]{Remark}

\newcommand{\W}{W^{1,2}}
\newcommand{\WO}{\W(\Omega)}
\newcommand{\nrm}[1]{\lVert #1 \rVert}
\newcommand{\nO}[1]{\nrm{#1}_{\WO}}
\newcommand{\dual}[2]{\langle\!\langle #1 , #2 \rangle\!\rangle}
\newcommand{\Shyb}{S_{\mathrm{hyb}}}
\newcommand{\Vhyb}{V_{\mathrm{hyb}}}
\newcommand{\uhyb}{u^{\star}_{\mathrm{hyb}}}
\newcommand{\ustar}{u^{\star}}
\newcommand{\Yr}{Y_r}
\newcommand{\Zr}{Z_r}
\newcommand{\Ehyb}{E}
\DeclareMathOperator*{\argmin}{arg\,min}

\title{The Hybrid Full Order--Reduced Order Schwarz Alternating Method Converges to Minimizers}
\author[1]{Anthony Gruber\thanks{Correspondence to: \texttt{adgrube@sandia.gov}}}
\affil[1]{\small{Center for Computing Research, Sandia National Laboratories, USA}}
\date{}

\begin{document}
\maketitle

\begin{abstract}
\noindent The goal of this note is to prove convergence of the Schwarz alternating method for minimization problems involving domain decompositions with a full-order model (FOM) on one side and a reduced-order model (ROM) on the other. More precisely, I show strong convergence to the minimizer of the associated energy functional over this hybrid admissible space, at a geometric rate when the derivative of the energy is Lipschitz.
\end{abstract}

\section{Problem Setting}
\label{sec:setting}

Consider a Lipschitz domain $\Omega = \Omega_1 \cup \Omega_2$ that is the union of two open Lipschitz subdomains with nonempty overlap $O := \Omega_1 \cap \Omega_2$. As is standard in solid mechanics \cite{Ciarlet, MTA}, suppose that the boundary $\partial\Omega$ decomposes into two disjoint pieces,
$\partial\Omega = \partial_\varphi\Omega \cup \partial_T\Omega$ with $\partial_\varphi\Omega \cap \partial_T\Omega = \emptyset$.  Here, $\partial_\varphi\Omega$ denotes the ``Dirichlet boundary'' where a Dirichlet condition $\chi$ is prescribed, while $\partial_T\Omega$ denotes the ``traction boundary'' where an appropriate Neumann condition is prescribed. For $i \in \{1,2\}$
and $j \neq i$, denote
\[
  \partial_\varphi\Omega_i := \partial_\varphi\Omega \cap \partial\Omega_i,
  \qquad
  \partial_T\Omega_i := \partial_T\Omega \cap \partial\Omega_i,
  \qquad
  \Gamma_i := \partial\Omega_i \cap \Omega_j.
\]
Here, each $\partial_\varphi\Omega_i$ is the portion of the physical Dirichlet boundary inherited by $\Omega_i$, and $\Gamma_i$ is the Schwarz boundary of $\Omega_i$ lying in the interior of $\Omega$.  Figure~\ref{fig:setup-domain} provides a useful illustration.

\vspace{1pc}

\noindent This work considers the variational case where solutions to the PDE of interest are describable as minimizers of a suitable energy functional $\Phi:S\to\mathbb{R}$, where the space of global admissible solutions and its tangent space are given by:
\[
  S := \{ u \in \WO \mid u = \chi \text{ on } \partial_\varphi\Omega \},
  \qquad
  V := \{ v \in \WO \mid v = 0 \text{ on } \partial_\varphi\Omega \}.
\]
Without loss of generality, $\Omega_1$ will be called the full-order subdomain and $\Omega_2$ the
reduced-order subdomain.  The case of multiple subdomains and arbitrary combinations of FOM/ROM is similar, with the difference of successive iterates in Lemma~\ref{lem:transfer} taken over one full sweep.  Note that the open region
\[
  D := \Omega \setminus \bar{\Omega}_1 = \Omega_2 \setminus \bar{\Omega}_1
\]
is not covered by the full-order model (FOM), so the solution on $D$ is determined by the reduced-order model (ROM) alone.

\subsection{The hybrid and local admissible spaces}

To define the relevant function spaces for the hybrid problem, let $\Yr \subset \W(\Omega_2)$ be a finite-dimensional reduced space whose
elements vanish on the Schwarz boundary $\Gamma_2$ along with the Dirichlet boundary $\partial_\varphi\Omega_2$. The ROM function space on $D$ is the image of $\Yr$ under restriction,
\[
  \Zr := \{ y|_{D} : y \in \Yr \} \subset \W(D).
\]
Observe that $\Zr$ is also finite dimensional and therefore closed in $\W(D)$. Fixing an admissible lift $\ell \in S$ of the Dirichlet data $\chi$, the hybrid tangent and admissible spaces are given as the following subspaces of $\WO$,
\[
  \Vhyb := \{ v \in V : v|_{D} \in \Zr \},
  \qquad
  \Shyb := \ell + \Vhyb .
\]

\begin{remark}
    Notice that the overlap region $O$ is left unconstrained in the definition of $\Shyb$.  This is crucial, because replacing a ROM solution with a FOM one in the overlap $O$ during Schwarz iteration is not guaranteed to preserve the reduced-order function space.
\end{remark}


\vspace{1pc}

\begin{figure}[htbp]
  \centering
  \begin{subfigure}[t]{0.48\textwidth}
    \parbox[b][4.9cm][c]{\linewidth}{\centering
    \begin{tikzpicture}[x=0.88cm, y=0.88cm]
      \fill[fomcol!12] (2.0, 0) circle (2.0);
      \fill[romcol!12] (2.0, -1.0) rectangle (6.0, 1.0);
      \begin{scope}
        \clip (2.0, 0) circle (2.0);
        \fill[ovlcol!14] (2.0, -1.0) rectangle (6.0, 1.0);
      \end{scope}

      \draw[hybcol, line width=1.5pt]
        ({2.0 + 2.0*cos(30)}, 1.0) arc[start angle=30, end angle=330, radius=2.0];
      \draw[hybcol, line width=1.5pt] (6.0, -1.0) -- (6.0, 1.0);
      \draw[hybcol!80, dashed, line width=0.85pt]
        ({2.0 + 2.0*cos(30)}, 1.0) -- (6.0, 1.0);
      \draw[hybcol!80, dashed, line width=0.85pt]
        ({2.0 + 2.0*cos(30)}, -1.0) -- (6.0, -1.0);

      \draw[romcol, line width=1.1pt]
        ({2.0 + 2.0*cos(30)}, 1.0) -- (2.0, 1.0) -- (2.0, -1.0)
        -- ({2.0 + 2.0*cos(30)}, -1.0);
      \draw[fomcol, line width=1.1pt]
        ({2.0 + 2.0*cos(30)}, -1.0) arc[start angle=-30, end angle=30, radius=2.0];

      \node[hybcol, font=\footnotesize] at (1.00, 0) {$\Omega_1 \setminus \bar{\Omega}_2$};
      \node[hybcol, font=\footnotesize] at (3.00, 0) {$O$};
      \node[hybcol, font=\footnotesize] at (5.00, 0) {$D$};

      \node[romcol, font=\footnotesize] at (1.72, 0.65) {$\Gamma_2$};
      \node[fomcol, font=\footnotesize] at (4.18, 0.65) {$\Gamma_1$};

      \node[hybcol, font=\footnotesize, anchor=south east]
        at ({2.0 + 2.12*cos(140)}, {2.12*sin(140)}) {$\partial_\varphi\Omega_1$};
      \node[hybcol, font=\footnotesize, anchor=west] at (6.08, 0) {$\partial_\varphi\Omega_2$};
      \node[hybcol!85, font=\footnotesize, anchor=south] at (4.87, 1.08) {$\partial_T\Omega$};

      \draw[decorate, decoration={brace, amplitude=4.5pt}, thick, fomcol]
        (0, 2.14) -- (4.0, 2.14)
        node[midway, above=4.5pt, inner sep=2pt, font=\footnotesize] {$\Omega_1$ (FOM)};
      \draw[decorate, decoration={brace, amplitude=4.5pt, mirror}, thick, romcol]
        (2.0, -2.14) -- (6.0, -2.14)
        node[midway, below=4.5pt, inner sep=2pt, font=\footnotesize] {$\Omega_2$ (ROM)};
    \end{tikzpicture}}
    \caption{Two-subdomain decomposition $\Omega = \Omega_1 \cup \Omega_2$ with overlap $O = \Omega_1 \cap \Omega_2$ and pure ROM region $D = \Omega \setminus \bar{\Omega}_1$.}
    \label{fig:setup-domain}
  \end{subfigure}\hfill
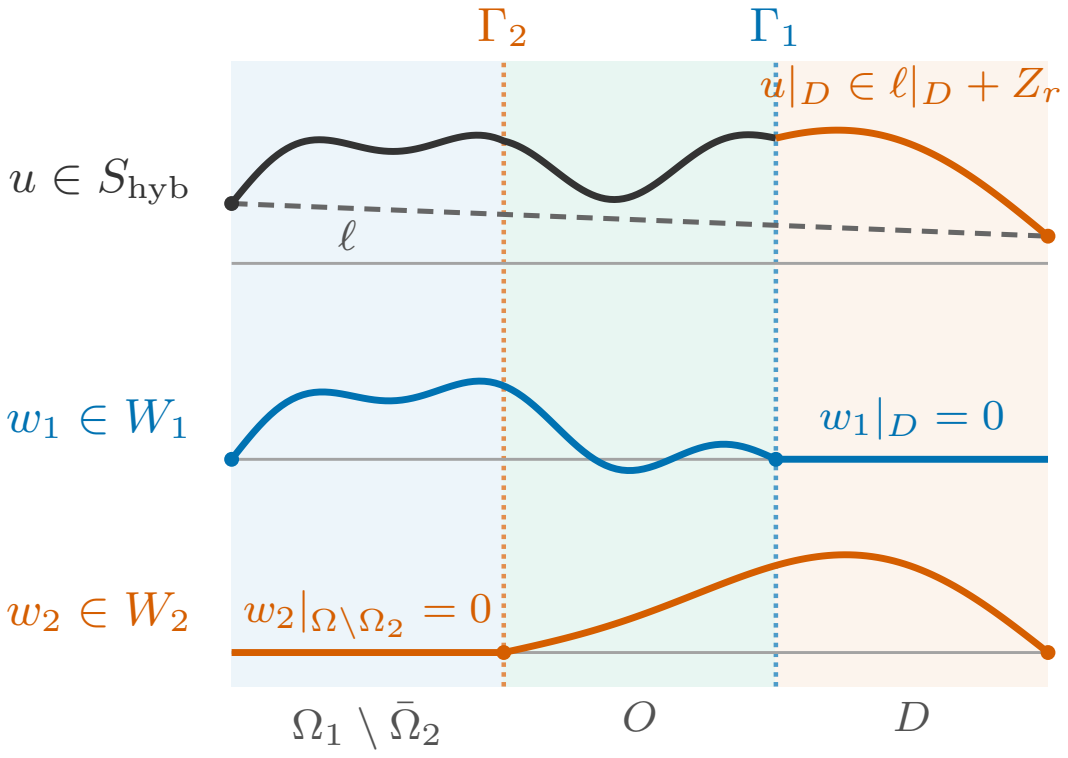
  \begin{subfigure}[t]{0.48\textwidth}
    \parbox[b][4.9cm][c]{\linewidth}{\centering
    \begin{tikzpicture}[x=0.90cm, y=0.90cm]
      \fill[fomcol!7] (0, -0.25) rectangle (2.0, 4.35);
      \fill[ovlcol!9] (2.0, -0.25) rectangle (4.0, 4.35);
      \fill[romcol!7] (4.0, -0.25) rectangle (6.0, 4.35);

      \draw[romcol!70, densely dotted, line width=0.85pt] (2.0, -0.25) -- (2.0, 4.35);
      \draw[fomcol!70, densely dotted, line width=0.85pt] (4.0, -0.25) -- (4.0, 4.35);
      \node[romcol, font=\footnotesize, inner sep=2pt, anchor=south] at (2.0, 4.37) {$\Gamma_2$};
      \node[fomcol, font=\footnotesize, inner sep=2pt, anchor=south] at (4.0, 4.37) {$\Gamma_1$};

      \node[hybcol!85, font=\scriptsize, inner sep=2pt, anchor=north] at (1.00, -0.28) {$\Omega_1 \setminus \bar{\Omega}_2$};
      \node[hybcol!85, font=\scriptsize, inner sep=2pt, anchor=north] at (3.00, -0.28) {$O$};
      \node[hybcol!85, font=\scriptsize, inner sep=2pt, anchor=north] at (5.00, -0.28) {$D$};

      \foreach \ybase in {2.86, 1.42, 0.0} {
        \draw[hybcol!45, line width=0.55pt] (0, \ybase) -- (6.0, \ybase);
      }

      \draw[hybcol!75, densely dashed, line width=0.95pt] (0, 3.30) -- (6.0, 3.06);
      \node[hybcol!85, font=\scriptsize] at (0.85, 3.07) {$\ell$};

      \draw[hybcol, line width=1.3pt]
        plot[domain=0:2.0, samples=60]
          (\x, {3.30 - 0.04*\x
                    + 0.40*sin(180*\x/4.0) + 0.26*sin(360*\x/4.0) + 0.14*sin(900*\x/4.0)})
        -- plot[domain=2.0:4.0, samples=60]
          (\x, {3.30 - 0.04*\x
                    + 0.40*sin(180*\x/4.0) + 0.26*sin(360*\x/4.0) + 0.14*sin(900*\x/4.0)
                    + 0.64*sin(180*(\x-2.0)/4.0) - 0.18*sin(360*(\x-2.0)/4.0)});
      \draw[romcol, line width=1.3pt]
        plot[domain=4.0:6.0, samples=60]
          (\x, {3.30 - 0.04*\x
                    + 0.64*sin(180*(\x-2.0)/4.0) - 0.18*sin(360*(\x-2.0)/4.0)});
      \fill[hybcol] (0, 3.30) circle (1.4pt);
      \fill[romcol] (6.0, 3.06) circle (1.4pt);
      \node[hybcol, font=\footnotesize, anchor=east] at (-0.14, 3.46) {$u \in \Shyb$};
      \node[romcol, font=\scriptsize] at (5.00, 4.16) {$u|_{D} \in \ell|_{D} + \Zr$};

      \draw[fomcol, line width=1.3pt]
        plot[domain=0:4.0, samples=100]
          (\x, {1.42 + 0.40*sin(180*\x/4.0) + 0.26*sin(360*\x/4.0) + 0.14*sin(900*\x/4.0)})
        -- (6.0, 1.42);
      \fill[fomcol] (0, 1.42) circle (1.4pt) (4.0, 1.42) circle (1.4pt);
      \node[fomcol, font=\footnotesize, anchor=east] at (-0.14, 1.72) {$w_1 \in W_1$};
      \node[fomcol, font=\scriptsize] at (5.00, 1.72) {$w_1|_{D} = 0$};

      \draw[romcol, line width=1.3pt]
        (0, 0) -- (2.0, 0)
        -- plot[domain=2.0:6.0, samples=100]
          (\x, {0.64*sin(180*(\x-2.0)/4.0) - 0.18*sin(360*(\x-2.0)/4.0)});
      \fill[romcol] (2.0, 0) circle (1.4pt) (6.0, 0) circle (1.4pt);
      \node[romcol, font=\footnotesize, anchor=east] at (-0.14, 0.30) {$w_2 \in W_2$};
      \node[romcol, font=\scriptsize] at (1.00, 0.28) {$w_2|_{\Omega \setminus \Omega_2} = 0$};
    \end{tikzpicture}}
    \caption{One-dimensional centerline profiles illustrating $u = \ell + w_1 + w_2 \in \Shyb$ with lift $\ell \in S$ and corrections $w_1 \in W_1$, $w_2 \in W_2$.}
    \label{fig:setup-spaces}
  \end{subfigure}
  \caption{Geometry and local spaces for the hybrid Schwarz decomposition. Solid outer edges denote the Dirichlet boundary $\partial_\varphi\Omega$ and dashed outer edges denote the traction boundary $\partial_T\Omega$. In panel~\subref{fig:setup-spaces}, the dashed lift $\ell \in S$ carries the Dirichlet data $\chi$, corrections in $W_1$ vanish on $D$, and corrections in $W_2 = \Ehyb_2\Yr$ vanish outside $\Omega_2$ while remaining nonzero on $O$.}
  \label{fig:setup}
\end{figure}

\noindent During the hybrid Schwarz iteration, each iterate is updated with an additive correction drawn from one of two fixed subspaces of $\Vhyb$. The local full-order space consists of corrections supported in $\Omega_1$,
\[
  W_1 := \{ w \in \Vhyb \mid w = 0 \text{ a.e.\ on } \Omega \setminus \Omega_1 \}.
\]
Since these corrections vanish on $D$, the constraint $w|_{D} \in \Zr$ is satisfied automatically and $W_1$ is simply the set of tangent vectors $v \in V$ vanishing a.e.\ outside $\Omega_1$.  Conversely, the local reduced-order space $W_2$ is the image of $\Yr$ under extension by zero, which is well defined in $\WO$ since its elements vanish on $\Gamma_2$. Precisely, let $W_2 := \Ehyb_2 \Yr$ in terms of the $\W$-isometry $\Ehyb_2 \colon \Yr \to V$ given by
\[
  (\Ehyb_2 y)(x) =
  \begin{cases}
    y(x), & x \in \Omega_2, \\
    0,    & x \in \Omega \setminus \Omega_2.
  \end{cases}
\]
Notice that $(\Ehyb_2 y)|_{D} = y|_{D} \in \Zr$, so that $W_2 \subset \Vhyb$.
Moreover, elements of $W_2$ may be nonzero on the overlap $O$, so that ROM updates can pass information to the next FOM update.  The domain geometry and the structure of $\Shyb$, $W_1$, and $W_2$ are illustrated in Figure~\ref{fig:setup}.

\vspace{1pc}

\noindent Given the energy functional $\Phi \colon S \to \mathbb{R}$ and an initial condition $u^{(0)} \in \Shyb$, the $n^{\mathrm{th}}$ hybrid Schwarz iterate is defined as the correction
\begin{equation}
  u^{(n)} := u^{(n-1)} + w^{(n)},
  \qquad
  w^{(n)} \in \argmin_{w \in W_{i(n)}} \Phi\bigl[ u^{(n-1)} + w \bigr],
  \label{eq:iteration}
\end{equation}
where the notation $i(n) = 1[n\,\mathrm{odd}] + 2[n\,\mathrm{even}]$ is employed for convenience.  
Equivalently, $u^{(n)}$ minimizes the energy $\Phi$ over the closed affine space
\begin{equation}
  S^{(n)} := u^{(n-1)} + W_{i(n)} .
  \label{eq:affinestep}
\end{equation}
The goal is to prove that $\Phi$ has a unique minimizer over $\Shyb$ that is the limit of the sequence $u^{(n)}$.

\subsection{Assumptions}\label{subsec:assumptions}

The analysis of the iteration \eqref{eq:iteration} will rely on a few basic assumptions regarding the energy $\Phi$.  These are stated on the ambient set $S \supset \Shyb$ for convenience. First, define the sub-level sets
\[
  K_R := \{ u \in S : \Phi[u] \le R \},
\]
and let $\nO{\cdot}$ denote the ambient $\WO$ norm and $\dual{\cdot}{\cdot}$ the usual duality pairing between $V'$ and $V$. For a closed subspace $A_0 \subseteq V$ and functional $f \in V'$, the dual norm is given by
\begin{equation}
  \nrm{f}_{A_0'} := \sup\bigl\{ \dual{f}{w} : w \in A_0, \ \nO{w} \le 1 \bigr\},
  \label{eq:dualnorm}
\end{equation}
so that $\nrm{f}_{A_0'} \le \nrm{f}_{B_0'}$ whenever $A_0 \subseteq B_0$. Every
bound assumed below in the $V'$ norm therefore descends automatically to any subspace.

\begin{assumption}
\label{assump:energy}
The energy functional $\Phi \colon S \to \mathbb{R}$ is Fr\'echet differentiable
and uniformly convex on sub-level sets. That is, for every
$R \in \mathbb{R}$ there exists $\alpha_R > 0$ with
\begin{equation}
  \Phi[v] \ \ge\ \Phi[u] + \dual{\Phi'[u]}{v-u}
           + \frac{\alpha_R}{2} \nO{v-u}^2
  \qquad \forall\, u,v \in K_R .
  \label{eq:ucvx}
\end{equation}
\end{assumption}

\begin{assumption}
\label{assump:unifcont}
The Fr\'echet derivative $\Phi' \colon S \to V'$ is uniformly continuous on sub-level sets.  That is, for every $R \in \mathbb{R}$ there is a modulus $\omega_R$, with
$\omega_R(t) \to 0$ as $t \to 0$, such that
\begin{equation}
  \nrm{\Phi'[u] - \Phi'[v]}_{V'} \ \le\ \omega_R\bigl( \nO{u-v} \bigr)
  \qquad \forall\, u,v \in K_R .
  \label{eq:unifcont}
\end{equation}
\end{assumption}

\noindent Observe that uniform continuity is too weak to prove a meaningful convergence rate estimate, since no control is exerted on how the modulus $\omega$ may approach zero.  Therefore, the rate estimates of Section~\ref{sec:rate} will replace $\omega$ by a Lipschitz
constant.  Given $M \subseteq S$, the derivative $\Phi'$ is \emph{$L_M$-Lipschitz on $M$} when
\begin{equation}
  \nrm{\Phi'[u] - \Phi'[v]}_{V'} \ \le\ L_M \nO{u-v}
  \qquad \forall\, u,v \in M .
  \label{eq:lip}
\end{equation}
In this case, uniform continuity \eqref{eq:unifcont} holds on $M$ with modulus $\omega_M(t) = L_M t$.

\vspace{1pc}

\noindent It is worth mentioning that Assumption~\ref{assump:energy} is stated minimally and recovers the assumptions made in Mota, Tezaur, and Alleman \cite{MTA} for the proof of FOM/FOM Schwarz convergence. Indeed, strict convexity follows from \eqref{eq:ucvx} since both $u,v \in S$ are in the sub-level set $K_R$ for $R = \max\{\Phi[u],\Phi[v]\}$.  Weak lower semicontinuity also follows from this and the fact that a Fr\'echet differentiable functional is (strongly) continuous, since a convex and strongly continuous functional is weakly lower semicontinuous on a closed convex set.  Finally, coercivity and a global lower bound follow from \eqref{eq:ucvx} and Fr\'echet differentiability.  To see this, fix any $R \in \mathbb{R}$ with $K_R \neq \emptyset$ and any $u_0 \in K_R$.  Then, every $v \in K_R$ satisfies
\[
  R - \Phi[u_0]
  \ \ge\ \Phi[v] - \Phi[u_0]
  \ \ge\ -\nrm{\Phi'[u_0]}_{V'} \nO{v - u_0} + \frac{\alpha_R}{2}\nO{v - u_0}^2 .
\]
Since $\alpha_R > 0$, this forces every sub-level set $K_R$ to be bounded, i.e., $\Phi[u] \to +\infty$ as $\nO{u} \to \infty$, and also yields
\[
  \inf_{v \in S} \Phi[v]
  \ =\ \inf_{v \in K_R} \Phi[v]
  \ \ge\ \Phi[u_0] - \frac{1}{2\alpha_R}\nrm{\Phi'[u_0]}_{V'}^2 > -\infty .
\]

\begin{remark}
\label{rem:scope}
Assumptions~\ref{assump:energy} and \ref{assump:unifcont} hold for linear elasticity, and for small-strain models whose energy density is uniformly convex with Lipschitz derivative.  They cannot hold globally for finite deformations, since convexity is incompatible with frame indifference and the blow-up of the stored energy as $\det \nabla u \to 0^+$ \cite[Theorem~4.8-1]{Ciarlet}.  In this case, Theorems~\ref{thm:convergence} and \ref{thm:rate} still apply to the discretized problem near a stable equilibrium, i.e., where the second variation of $\Phi$ is positive definite, provided that the iterates remain in a convex neighborhood where the assumptions hold.  Here, $\uhyb$ is the minimizer of $\Phi$ over the part of $\Shyb$ in this neighborhood.
\end{remark}

\section{Lemmata}
\label{sec:lemmata}

The main results of this note require certain sub-results that simplify their presentation.  This section records these sub-results along with their proofs.  First, observe that an arbitrary hybrid tangent vector splits into a FOM part and a ROM part with norm control.

\begin{proposition}
\label{prop:stable}
Suppose the restriction map $\pi \colon \Yr \to \Zr$, $\pi y := y|_{D}$, admits a
bounded right inverse $\iota \colon \Zr \to \Yr$ with $\pi \circ \iota = \mathrm{Id}_{\Zr}$.
Then there is a constant $C_0 \le \max(1, \nrm{\iota})$ such that every
$v \in \Vhyb$ splits as $v = w_1 + w_2$ with $w_1 \in W_1$, $w_2 \in W_2$ and
\begin{equation}
  \max\bigl(\nO{w_1}, \nO{w_2}\bigr) \ \le\ C_0 \nO{v} .
  \label{eq:stable}
\end{equation}
Moreover, $C_0 \ge 1$ whenever $W_1 \not\subseteq W_2$.
\end{proposition}

\begin{proof}
Let $v \in \Vhyb$, so $v|_{D} \in \Zr$. Set $z := \iota(v|_{D}) \in \Yr$ and
\[
  w_2 := \Ehyb_2 z \in W_2, \qquad w_1 := v - w_2 .
\]
Observe that both $w_1,w_2 \in \Vhyb$ and $v = w_1 + w_2$ by construction.  Moreover, since $\iota$ is a right inverse of $\pi$, it follows that $w_2|_{D} = z|_{D} = v|_{D}$ and
hence $w_1|_{D} = 0$. Therefore, $w_1$ vanishes a.e.\ on $D = \Omega \setminus \bar{\Omega}_1$, and hence a.e.\ on $\Omega \setminus \Omega_1$ since $\Omega_1$ is Lipschitz, so $w_1 \in W_1$.  To prove stability, if $\Zr = \{0\}$ then $\iota = 0$, $w_2 = 0$, and $w_1 = v$, giving \eqref{eq:stable} with $C_0 = 1$.  Suppose now that $\Zr \neq \{0\}$.  Since $\pi \circ \iota = \mathrm{Id}_{\Zr}$ and restriction to $D$ has norm at most one, we have $\nrm{\iota} \ge 1$.  Because $\Omega_1$ and $D$ are disjoint and $\mathrm{meas}(\Gamma_1) = 0$, the squared norm splits as
\[
  \nO{v}^2 = \nrm{v}_{\W(\Omega_1)}^2 + \nrm{v}_{\W(D)}^2 .
\]
Since $\Ehyb_2$ is an isometry and $z|_{D} = v|_{D}$, it follows that
\[
  \nrm{z}_{\W(O)}^2 + \nrm{v}_{\W(D)}^2
  = \nrm{z}_{\W(\Omega_2)}^2
  = \nO{w_2}^2
  \le \nrm{\iota}^2 \nrm{v}_{\W(D)}^2 .
\]
This yields norm control on $w_2$,
\[\nO{w_2} \le \nrm{\iota}\nrm{v}_{\W(D)} \le \nrm{\iota}\nO{v},\] 
as well as norm control on $z$,
\[\nrm{z}_{\W(O)} \le \sqrt{\nrm{\iota}^2 - 1}\,\nrm{v}_{\W(D)}.\]
Since $w_1$ vanishes on $D$ and $\Ehyb_2 z$ vanishes on $\Omega_1 \setminus O$, the triangle inequality on $\Omega_1$ and Cauchy--Schwarz in $\mathbb{R}^2$ give
\[
  \nO{w_1}
  = \nrm{v - \Ehyb_2 z}_{\W(\Omega_1)}
  \le \nrm{v}_{\W(\Omega_1)} + \sqrt{\nrm{\iota}^2 - 1}\,\nrm{v}_{\W(D)}
  \le \nrm{\iota} \nO{v} .
\]
Hence \eqref{eq:stable} holds with $C_0 \le \max(1, \nrm{\iota})$.  For the lower bound, if $W_1 \not\subseteq W_2$, choose a nonzero $v \in W_1$ orthogonal to $W_1 \cap W_2$ in $\WO$.  For any splitting $v = w_1 + w_2$ with $w_1 \in W_1$ and $w_2 \in W_2$, we have $w_2 = v - w_1 \in W_1 \cap W_2$.  Therefore $v \perp w_2$, and hence 
\[\nO{w_1}^2 = \nO{v - w_2}^2 = \nO{v}^2 + \nO{w_2}^2 \ge \nO{v}^2,\]
forcing $C_0 \ge 1$.
\end{proof}

\noindent Note that the decomposition in Proposition~\ref{prop:stable} is always satisfied in the present setting of a finite dimensional ROM space.  To see this, recall that
$\Yr$ and $\Zr$ are finite dimensional and $\pi$ is surjective by definition of
$\Zr$.  Therefore, a bounded right inverse exists once a complement of $\ker \pi \subset \Yr$ is
chosen.  Moreover, the condition that $W_1 \not\subseteq W_2$ holds automatically here since $W_1$ is infinite dimensional while $W_2$ is finite dimensional.

\begin{remark}
\label{rem:constant}
The stability constant $C_0$ in Proposition~\ref{prop:stable} depends strongly on the choice of reduced basis.  Let $\sigma_{\min}$ be the smallest singular value of $\pi$ restricted to
$(\ker \pi)^{\perp}$ in the relevant inner products. Then the minimal-norm right inverse is the Moore--Penrose pseudoinverse $\iota = \pi^+$, which satisfies
$\nrm{\iota} = \sigma_{\min}^{-1}$, while every other right inverse has norm at least $\sigma_{\min}^{-1}$. In this sense, $\nrm{\iota}$ measures how well an element of the ROM space is determined by its restriction to $D$. Two ROM functions that are nearly
indistinguishable on $D$ but clearly distinct on the overlap make $\pi$
nearly non-injective and $\nrm{\iota}$ large.  Therefore, the reduced basis should be designed so that it is well conditioned after restriction to $D$.
\end{remark}

\noindent The next result establishes control on the error of the Schwarz iterates in terms of the energy, and control on the energy in terms of its Fr\'echet derivative.  Both inequalities are consequences of strong convexity, and the second is often known as Polyak--\L ojasiewicz \cite{Polyak, KNS}.

\begin{lemma}
\label{lem:comparable}
Let $A \subseteq S$ be a closed affine subspace with tangent space
$A_0 \subseteq V$, and suppose $\Phi$ attains a unique minimum $u_A$ on $A$.
Letting $u \in A$ with $\Phi[u] \le R$ and writing $\alpha := \alpha_R$, it follows that
\begin{equation}
  \frac{\alpha}{2} \nO{u - u_A}^2
  \ \le\ \Phi[u] - \Phi[u_A]
  \ \le\ \frac{1}{2\alpha} \nrm{\Phi'[u]}_{A_0'}^2 .
  \label{eq:three}
\end{equation}
If $\Phi'$ is additionally $L$-Lipschitz on $K_R$, then
\begin{equation}
  \Phi[u] - \Phi[u_A] \ \le\ \frac{L}{2} \nO{u - u_A}^2
  \qquad\text{and}\qquad
  \nrm{\Phi'[u]}_{A_0'} \ \le\ L \nO{u - u_A} .
  \label{eq:lipside}
\end{equation}
\end{lemma}

\begin{proof}
Since $u_A$ minimizes $\Phi$ over $A$, the first-order optimality condition reads
\begin{equation}
  \dual{\Phi'[u_A]}{w} = 0 \qquad \forall\, w \in A_0.
  \label{eq:foc}
\end{equation}
Moreover, $u - u_A \in A_0$, and both $u, u_A \in A \cap K_R$ since $\Phi[u_A] \le \Phi[u] \le R$.  It follows from \eqref{eq:ucvx} and \eqref{eq:foc} that
\[
  \Phi[u] \ \ge\ \Phi[u_A] + \dual{\Phi'[u_A]}{u-u_A} + \frac{\alpha}{2}\nO{u-u_A}^2
  \ =\ \Phi[u_A] + \frac{\alpha}{2}\nO{u-u_A}^2,
\]
establishing the left inequality of \eqref{eq:three}.  On the other hand, \eqref{eq:ucvx} also implies
\[
  \Phi[u_A] \ \ge\ \Phi[u] + \dual{\Phi'[u]}{u_A-u} + \frac{\alpha}{2} \nO{u_A-u}^2,
\]
leading to the second inequality of \eqref{eq:three}:
\begin{align*}
  \Phi[u] - \Phi[u_A]
  \ &\le\ -\dual{\Phi'[u]}{u_A-u} - \frac{\alpha}{2}\nO{u_A-u}^2 \\
  &\le\ \nrm{\Phi'[u]}_{A_0'} \nO{u_A-u} - \frac{\alpha}{2}\nO{u_A-u}^2
  \ \le\ \frac{1}{2\alpha} \nrm{\Phi'[u]}_{A_0'}^2 ,
\end{align*}
where the last inequality follows from $as - \tfrac{\alpha}{2}s^2 \le \tfrac{a^2}{2\alpha}$ for
$s \ge 0$. Now, suppose that $\Phi'$ is $L$-Lipschitz, and observe that the set $K_R$ is convex since $\Phi$ is convex.  Since $A$ is affine, the line segment from $u_A$ to $u$ lies in $K_R \cap A$.  Therefore, \eqref{eq:foc} and the Fundamental Theorem of Calculus imply
\begin{align*}
  \Phi[u] - \Phi[u_A]
  \ &=\ \int_0^1 \dual{\Phi'\bigl[u_A + t(u-u_A)\bigr] - \Phi'[u_A]}{u - u_A}\,\mathrm{d}t \\
  &\le\ \int_0^1 L\,t\, \nO{u-u_A}^2 \,\mathrm{d}t
  \ =\ \frac{L}{2} \nO{u - u_A}^2,
\end{align*}
establishing the first inequality of \eqref{eq:lipside}.
The second follows directly from Lipschitz continuity and \eqref{eq:foc}, since
\[
  \nrm{\Phi'[u]}_{A_0'}
  \ =\ \nrm{\Phi'[u] - \Phi'[u_A]}_{A_0'}
  \ \le\ L \nO{u-u_A}. \qedhere
\]
\end{proof}

\noindent Before moving to the next result, it is worth extracting a useful Corollary that establishes control on the error in terms of the residual.

\begin{corollary}
\label{cor:estimator}
Under the hypotheses of Lemma~\ref{lem:comparable}, suppose additionally that $\Phi'$ is $L$-Lipschitz on $K_R$ with $L > 0$. Then for every $u \in A \cap K_R$,
\begin{equation}
  \frac{1}{L} \nrm{\Phi'[u]}_{A_0'}
  \ \le\ \nO{u - u_A}
  \ \le\ \frac{1}{\alpha} \nrm{\Phi'[u]}_{A_0'} .
  \label{eq:twosided}
\end{equation}
\end{corollary}

\noindent The final ingredient necessary for proving convergence converts control on successive Schwarz iterates to control on the minimization residual.

\begin{lemma}
\label{lem:transfer}
Suppose $\Phi'$ has modulus of continuity
$\omega_M$ on the set $M \subseteq S$. Let $C_0$ be the stability constant in \eqref{eq:stable}, and let $n \ge 2$ be large enough that
$u^{(n)}, u^{(n-1)} \in M$. Then
\begin{equation}
  \nrm{\Phi'[u^{(n)}]}_{V_{\mathrm{hyb}}'}
  \ \le\ C_0\, \omega_M\bigl( \nO{u^{(n)} - u^{(n-1)}} \bigr) .
  \label{eq:resbygap}
\end{equation}
\end{lemma}

\begin{proof}
Invoking Proposition~\ref{prop:stable}, let $v \in \Vhyb$ and split $v = w_1 + w_2$. Without loss of generality, suppose $(i(n),i(n-1)) = (1,2)$, so that step $n$ is FOM and step $n-1$ is ROM (if not, interchange the roles of $W_1$ and $W_2$ below).  Recall that each iterate minimizes $\Phi$ and therefore
\begin{equation}
  \dual{\Phi'[u^{(n)}]}{w} = 0 \qquad \forall\, w \in W_{i(n)},
  \label{eq:stepfoc}
\end{equation}
holds for all $n \ge 1$.  In particular, it follows that
\[
  \dual{\Phi'[u^{(n)}]}{v}
  = \dual{\Phi'[u^{(n)}]}{w_2}
  = \dual{\Phi'[u^{(n)}] - \Phi'[u^{(n-1)}]}{w_2} .
\]
By definition of the dual norm and stability of the decomposition \eqref{eq:stable}, it follows that
\begin{align*}
  \bigl| \dual{\Phi'[u^{(n)}]}{v} \bigr|
  \ &\le\ \nrm{\Phi'[u^{(n)}] - \Phi'[u^{(n-1)}]}_{V'} \nO{w_2} \\
  &\le\ C_0\, \omega_M\bigl( \nO{u^{(n)} - u^{(n-1)}} \bigr) \nO{v} .
\end{align*}
The result follows from taking the supremum over $v \in \Vhyb$ with $\nO{v} \le 1$.
\end{proof}

\section{Hybrid Schwarz Convergence}
\label{sec:sequence}

The lemmata of Section~\ref{sec:lemmata} now enable a convergence proof for the hybrid Schwarz iteration \eqref{eq:iteration}. It is convenient to denote the energy of the initial condition as $R_0 := \Phi[u^{(0)}]$, along with the abbreviations
\[
  \alpha := \alpha_{R_0}, \qquad \omega := \omega_{R_0}, \qquad L := L_{K_{R_0}}.
\]
In this way, every invocation of uniform convexity, uniform continuity, or Lipschitz continuity in the following should be understood with reference to a fixed sub-level set $K_{R_0}$.  The following intermediate result establishes well-posedness of the hybrid Schwarz iteration.

\begin{proposition}
\label{prop:basic}
Let Assumption~\ref{assump:energy} hold.  Then, the energy $\Phi$ attains a unique minimum $\uhyb$ on $\Shyb$, the hybrid Schwarz iteration \eqref{eq:iteration} is well posed, and every iterate satisfies $u^{(n)} \in \Shyb \cap K_{R_0}$ along with $\uhyb$.  Moreover, the sequence of energies $\{\Phi[u^{(n)}]\}$ is nonincreasing and convergent,
and the increments $e^{(n)} := u^{(n)} - u^{(n-1)} \in W_{i(n)}$ satisfy
\begin{equation}
  \frac{\alpha}{2} \nO{e^{(n)}}^2
  \ \le\ \Phi[u^{(n-1)}] - \Phi[u^{(n)}] \ \longrightarrow\ 0 .
  \label{eq:gapbyenergy}
\end{equation}
\end{proposition}

\begin{proof}
First, note that the restriction map $\bar{\pi}(v) = v|_{D}$ is continuous from $\WO$ into $\W(D)$ and $\Zr \subset \W(D)$ is closed.  Therefore, the intersection $\Vhyb = V \cap \bar{\pi}^{-1}(\Zr)$ of $V$ with the (continuous) preimage of a closed set is closed in $V$, and hence $\Shyb = \ell + \Vhyb$ is closed in $S$. Coercivity and weak lower semicontinuity now yield existence of a minimizer $\uhyb \in \Shyb$ by the direct method in the calculus of variations, and uniqueness follows since any two minimizers lie in a common sub-level set where $\Phi$ is uniformly convex.  This shows that the minimization of $\Phi$ over $\Shyb$ is well posed.

Similarly, $W_1$ is a closed subspace of $\Vhyb$ and $W_2$ is finite dimensional.  Therefore, each correction space $S^{(n)}$ of \eqref{eq:affinestep} is closed and convex, and the same argument yields a unique solution $u^{(n)}$ to each subproblem in the Schwarz iteration \eqref{eq:iteration}.
Feasibility of these iterates follows by induction: since $u^{(0)} \in \Shyb$ and $w^{(n)} \in W_{i(n)} \subset \Vhyb$, the inclusion $u^{(n-1)} \in \Shyb$ implies the corresponding inclusion $u^{(n)} \in \Shyb$.  Since the zero correction is admissible for each subproblem, $u^{(n-1)} \in S^{(n)}$ and
\[
  \Phi[u^{(n)}] \ =\ \min_{u \in S^{(n)}} \Phi[u] \ \le\ \Phi[u^{(n-1)}].
\]
Since $\Phi[u^{(n)}] \ge \Phi[\uhyb]$ for every $n \ge 0$, monotonicity implies convergence of the energy sequence.  In particular, $\Phi[u^{(n)}] \le R_0$ for every $n \ge 0$ and $\Phi[\uhyb] \le \Phi[u^{(0)}] = R_0$, so that the minimizer and all iterates lie in the sub-level set $K_{R_0}$.  The increment convergence statement \eqref{eq:gapbyenergy} is a direct consequence of Lemma~\ref{lem:comparable} with $A = S^{(n)}$, $A_0 = W_{i(n)}$, and $u_A = u^{(n)}$.  In particular, the left inequality of \eqref{eq:three} reduces to \eqref{eq:gapbyenergy} when $u = u^{(n-1)}$, whose right-hand side tends to zero since the energy sequence converges.
\end{proof}

\noindent The properties of the iteration \eqref{eq:iteration} established in Proposition~\ref{prop:basic} now lead immediately to the following convergence result for the hybrid FOM/ROM Schwarz iteration.

\begin{theorem}
\label{thm:convergence}
Suppose Assumptions~\ref{assump:energy} and \ref{assump:unifcont} hold, and that the stable decomposition \eqref{eq:stable} holds with constant $C_0$.  Then, the hybrid Schwarz iterates $u^{(n)} \to \uhyb$ converge strongly in $\WO$.  Moreover, the energies $\Phi[u^{(n)}] \to \Phi[\uhyb]$ converge as well.
\end{theorem}

\begin{proof}
By Proposition~\ref{prop:basic}, every iterate $u^{(n)}$ lies in $K_{R_0}$, where $\Phi'$ has modulus of continuity $\omega$.  Combining Lemma~\ref{lem:transfer} ($M = K_{R_0}$) with Proposition~\ref{prop:basic} yields
\[
  \nrm{\Phi'[u^{(n)}]}_{V_{\mathrm{hyb}}'}
  \ \le\ C_0\, \omega\bigl( \nO{e^{(n)}} \bigr) \longrightarrow 0, \qquad n \ge 2,
\]
since $\nO{e^{(n)}} \to 0$ by \eqref{eq:gapbyenergy}.  Both conclusions now follow directly from inequality \eqref{eq:three} of Lemma~\ref{lem:comparable}.
\end{proof}

\noindent As noted before, this argument does not apply to formulations of hybrid Schwarz that replace the entire solution on $\Omega_2$ during the ROM step.  This holds for three separate reasons.  First, the zero update may not be admissible in the replacement case, so $u^{(n-1)}$ may not lie in $S^{(n)}$ as required for energy monotonicity (see Proposition~\ref{prop:basic}).  Second, the spaces $W_1,W_2 \subset \Vhyb$ may not be fixed independently of $n$, since the local spaces must move with the transferred boundary data under replacement and the pairing $\dual{\Phi'[u^{(n-1)}]}{w_2}$ is free to be nonzero.  Finally, it is essential that $\Shyb$ is affine with tangent $\Vhyb$ and the overlap is available to both correction spaces, whereas the replacement case hinders Proposition~\ref{prop:stable} since a FOM solution may not be ROM-representable on the overlap.


\section{A Geometric Rate Estimate}
\label{sec:rate}

Theorem~\ref{thm:convergence} proves convergence of the hybrid Schwarz iteration but does not provide a convergence rate.  The goal of this section is to prove a rate estimate by replacing the modulus of continuity $\omega$ with the Lipschitz assumption \eqref{eq:lip}.  It is worth noting that \eqref{eq:iteration} is a successive subspace correction method for minimizing $\Phi$ over $\Shyb = \ell + W_1 + W_2$.  Tai and Xu \cite[Theorem~3.1]{TX} prove that such methods converge geometrically per sweep under comparable convexity and Lipschitz assumptions, and the proof below follows a similar argument.  In the present setting, this yields a contraction at every subdomain solve.  The estimate is stated in terms of the energy error
\[
  \mathcal{E}_n := \Phi[u^{(n)}] - \Phi[\uhyb] \ \ge\ 0 .
\]
First, note that the Lipschitz constant is always at least as large as the convexity parameter. 


\begin{lemma}
\label{lem:alphaL}
Let $M \subseteq K_R$ contain two distinct points and suppose $\Phi'$ is
$L_M$-Lipschitz on $M$. Then $\alpha_R \le L_M$.
\end{lemma}

\begin{proof}
Adding \eqref{eq:ucvx} to itself with $u$ and $v$ interchanged gives
\[\dual{\Phi'[v]-\Phi'[u]}{v-u} \ge \alpha_R \nO{v-u}^2.
\] 
Since the definition
\eqref{eq:dualnorm} and the Lipschitz bound \eqref{eq:lip} give
\[\dual{\Phi'[v]-\Phi'[u]}{v-u} \le L_M \nO{v-u}^2,
\]
the result follows immediately.
\end{proof}

\noindent With this, there is the following geometric convergence result.

\begin{theorem}
\label{thm:rate}
Under the hypotheses of Theorem~\ref{thm:convergence}, let $M \subseteq S$ be a set on which $\Phi'$ is $L_M$-Lipschitz, and let $N \ge 2$ be an index with $u^{(n)} \in M$ for all $n \ge N-1$.  Writing
\[
  \kappa_M := \frac{L_M^2 C_0^2}{\alpha^2},
  \qquad
  \theta_M := \frac{\kappa_M}{1+\kappa_M} \in [0,1) ,
\]
the energy errors contract according to 
\begin{equation}
  \mathcal{E}_n \ \le\ \theta_M\, \mathcal{E}_{n-1} \qquad \forall\, n \ge N.
  \label{eq:contraction}
\end{equation}
Since this implies $\mathcal{E}_n \leq \theta_M^{\,n-N+1} \mathcal{E}_{N-1}$, it follows that the Schwarz iteration converges like
\[
  \nO{u^{(n)} - \uhyb} \ \le\ \sqrt{\frac{2\mathcal{E}_{N-1}}{\alpha}}\ \theta_M^{(n-N+1)/2} ,
  \qquad n \ge N-1 .
\]
\end{theorem}

\begin{proof}
The proof is a combination of three estimates. By Proposition~\ref{prop:basic} the iterate $u^{(n)}$ lies in $K_{R_0}$, so the right inequality of \eqref{eq:three} with $A = \Shyb$ and $A_0 = \Vhyb$ gives
\[
  \mathcal{E}_n \ \le\ \frac{1}{2\alpha} \nrm{\Phi'[u^{(n)}]}_{V_{\mathrm{hyb}}'}^2 .
\]
Moreover, both $u^{(n)}$ and $u^{(n-1)}$ lie in $M$ where $\Phi'$ has modulus $\omega_M(t) = L_M t$, so Lemma~\ref{lem:transfer} gives
\[
  \nrm{\Phi'[u^{(n)}]}_{V_{\mathrm{hyb}}'} \ \le\ L_M C_0 \nO{e^{(n)}} .
\]
Since simple rearrangement of \eqref{eq:gapbyenergy} yields
\[
  \nO{e^{(n)}}^2 \ \le\ \frac{2}{\alpha}\bigl( \mathcal{E}_{n-1} - \mathcal{E}_n \bigr) ,
\]
it follows that 
\[
  \mathcal{E}_n
  \ \le\ \frac{L_M^2 C_0^2}{2\alpha} \nO{e^{(n)}}^2
  \ \le\ \kappa_M \bigl( \mathcal{E}_{n-1} - \mathcal{E}_n \bigr) , 
\]
establishing $(1+\kappa_M)\mathcal{E}_n \le \kappa_M \mathcal{E}_{n-1}$ and \eqref{eq:contraction}.  Finally, iterating this gives $\mathcal{E}_n \le \theta_M^{\,n-N+1}\mathcal{E}_{N-1}$ for all $n \ge N-1$, and combining this with the left inequality of \eqref{eq:three} yields the stated bound on $\nO{u^{(n)} - \uhyb}$.
\end{proof}

\noindent The rate estimate in Theorem~\ref{thm:rate} is useful but not easily computable due to its reliance on the energy error $\mathcal{E}_{N-1}$, which involves the unknown minimum $\Phi[\uhyb]$.  On the other hand, the same argument bounds the error in terms of successive iterates.

\begin{corollary}
\label{cor:aposteriori}
Under the hypotheses of Theorem~\ref{thm:rate}, every iterate with $n \ge N$ satisfies
\begin{equation}
  \mathcal{E}_n \ \le\ \kappa_M \bigl( \Phi[u^{(n-1)}] - \Phi[u^{(n)}] \bigr),
  \qquad
  \nO{u^{(n)} - \uhyb} \ \le\ \frac{L_M C_0}{\alpha} \nO{e^{(n)}} .
  \label{eq:aposteriori}
\end{equation}
\end{corollary}

\begin{proof}
The first inequality is the final display in the proof of Theorem~\ref{thm:rate}, since $\mathcal{E}_{n-1} - \mathcal{E}_n = \Phi[u^{(n-1)}] - \Phi[u^{(n)}]$.  The second follows by combining \eqref{eq:three} on $\Shyb$ with Lemma~\ref{lem:transfer}, which gives
\[
  \nO{u^{(n)} - \uhyb}
  \ \le\ \frac{1}{\alpha} \nrm{\Phi'[u^{(n)}]}_{V_{\mathrm{hyb}}'}
  \ \le\ \frac{L_M C_0}{\alpha} \nO{e^{(n)}} . \qedhere
\]
\end{proof}

\noindent Notice that the increments, and hence the residuals by Lemma~\ref{lem:transfer}, decay at the same geometric rate, since \eqref{eq:gapbyenergy} and Theorem~\ref{thm:rate} imply
\[
  \nO{e^{(n)}}^2
  \ \le\ \frac{2}{\alpha}\, \mathcal{E}_{n-1}
  \ \le\ \frac{2\mathcal{E}_{N-1}}{\alpha}\, \theta_M^{\,n-N},
  \qquad n \ge N .
\]
Moreover, without a Lipschitz hypothesis, the same combination of \eqref{eq:three} and Lemma~\ref{lem:transfer} still gives
\[
  \nO{u^{(n)} - \uhyb} \ \le\ \frac{C_0}{\alpha}\, \omega\bigl(\nO{e^{(n)}}\bigr),
  \qquad n \ge 2 .
\]

\section{Remarks on the Result}
\label{sec:remarks}

The analysis above includes the FOM/FOM case.  To see this, suppose that $\Yr$ is replaced with the FOM local space
\[
  \{ y \in \W(\Omega_2) \mid y = 0 \text{ on } \Gamma_2 \cup \partial_\varphi\Omega_2 \} ,
\]
and that every $v \in V$ admits the stable decomposition \eqref{eq:stable}, as is standard for overlapping subdomains \cite{Lions, MTA}.  Then, there is the subspace inclusion $V = W_1 + W_2 \subseteq \Vhyb \subseteq V$, and it follows that
\[
  \Vhyb = V, \qquad \Shyb = S, \qquad \uhyb = \ustar .
\]
In the present setting of FOM/ROM Schwarz, the finite dimensionality of $\Yr$ was used only to ensure that $W_2$ and $\Vhyb$ are closed and that the norm bound \eqref{eq:stable} holds.  Therefore, Theorems~\ref{thm:convergence} and \ref{thm:rate} apply without change in the FOM/FOM setting, where they describe the convergence behavior of the classical Schwarz alternating method on two subdomains.

\vspace{1pc}

\noindent It is also worth mentioning how the assumptions in section~\ref{subsec:assumptions} connect to the hypotheses of Mota, Tezaur, and Alleman \cite{MTA}.  Their uniform continuity requirement is Assumption~\ref{assump:unifcont}, and their remaining requirements on $\Phi$ follow from Assumption~\ref{assump:energy} as discussed in Section~\ref{sec:setting}.  Note that the corrigendum \cite{MTAc} replaces strict convexity with the existence of at least one minimizer, which is also guaranteed by Assumption~\ref{assump:energy}. 
On the other hand, the rate estimate in \cite{MTA} is derived differently.  It is based on the comparison
\begin{equation}
  \nO{u^{(n)} - \ustar}^2 \ \le\ C_1 \nO{u^{(n+1)} - u^{(n)}}^2 ,
  \label{eq:comparison}
\end{equation}
which is a consequence of Corollary~\ref{cor:aposteriori} assumed to hold for some $C_1 > 0$ and all sufficiently large $n$.  Indeed, if $\Phi'$ is $L$-Lipschitz on $K_{R_0}$, then applying \eqref{eq:aposteriori} at step $n+1$ along with the triangle inequality gives
\[
  \nO{u^{(n)} - \ustar} \ \le\ \Bigl(1 + \frac{L C_0}{\alpha}\Bigr) \nO{u^{(n+1)} - u^{(n)}} ,
  \qquad n \ge 1 .
\]

\section*{AI Declaration}
Generative AI tools, namely Claude Opus 5.5 and Gemini 4 Neon, were used for figure generation, assumption pruning, mathematical proof checking, and mathematical typesetting.  They were also used for mathematical proof generation and technical remark generation in limited cases, namely parts of Proposition~\ref{prop:stable}, Remark~\ref{rem:scope}, Lemma~\ref{lem:comparable}, and section~\ref{sec:remarks}.  The author takes full responsibility for the content and correctness of the results.  
\section*{Acknowledgements}
Sandia National Laboratories is a multimission laboratory managed and operated by National Technology \& Engineering Solutions of Sandia, LLC, a wholly owned subsidiary of Honeywell International Inc., for the U.S. Department of Energy's National Nuclear Security Administration under contract DE-NA0003525.  This paper describes objective technical results and analysis. Any subjective views or opinions that might be expressed in the paper do not necessarily represent the views of the U.S. Department of Energy or the United States Government.

\end{document}